\documentclass[11pt,a4paper]{article}
\usepackage[T1]{fontenc}
\usepackage{amsmath,amssymb,amsthm,mathpazo}
\usepackage[scaled=.91]{helvet}
\usepackage[margin=29mm,top=28mm,bottom=28mm,headheight=15pt,headsep=13pt]{geometry}
\usepackage{microtype,booktabs,tikz,placeins,needspace,fancyhdr}
\usepackage[authoryear,round]{natbib}
\usepackage{caption}
\usepackage{hyperref}
\definecolor{link}{HTML}{005E65}
\definecolor{running}{HTML}{414D55}
\hypersetup{colorlinks=true,linkcolor=link,citecolor=link,urlcolor=link,
  pdftitle={The Cost of Solving a Discounted Bellman Equation at One State},
  pdfauthor={Denis Belomestny},
  pdfsubject={Query complexity of discounted Markov decision processes},
  pdfkeywords={Bellman equation, Markov decision process, generative model, query complexity},
  bookmarksnumbered=true}
\newtheorem{theorem}{Theorem}
\definecolor{accent}{HTML}{006660}
\definecolor{muted}{HTML}{4B6070}
\definecolor{linecol}{HTML}{A9BFBB}
\definecolor{focus}{HTML}{B0401F}
\newcommand{\E}{\mathbb E}
\newcommand{\Prob}{\mathbb P}
\newcommand{\B}{\mathcal B}
\newcommand{\Nbar}{\overline N}
\newcommand{\norm}[1]{\lVert #1\rVert_\infty}
\newcommand{\rms}[1]{\lVert #1\rVert_2}
\newcommand{\dist}{\operatorname{dist}_\infty}
\newcommand{\est}{\operatorname{Estimate}}
\newcommand{\algline}[2]{\par\noindent\hangindent=1.8em\hangafter=1\makebox[1.8em][l]{\bfseries #1}#2\par}

\title{\LARGE\bfseries The Cost of Solving a Discounted\\[3pt]
Bellman Equation at One State}
\author{Denis Belomestny\\[5pt]
  \small Faculty of Mathematics, University of Duisburg-Essen\\
  \small 45127 Essen, Germany\\[3pt]
  \small\href{mailto:denis.belomestny@uni-due.de}{denis.belomestny@uni-due.de}
  \enspace\textperiodcentered\enspace
  \href{https://denbel.github.io/}{\small denbel.github.io}}
\date{}

\begin{document}
\maketitle

\begin{abstract}
How many simulator calls are required to estimate the optimal discounted return starting from a given state? We examine a Markov decision process with two actions on the $d$-dimensional unit cube. The rewards are known, lie within the interval $[0, 1]$, and are 1-Lipschitz continuous with respect to the maximum norm. For both actions, the Wasserstein distance between the distributions of the successor states is at most equal to the initial distance. Let $H=1/(1-\gamma)$ be the effective horizon, given a discount factor $1/2 \le \gamma < 1$. For a small absolute error $\varepsilon$, let $N$ be the expected number of simulator calls in the minimax sense. We prove that $\log(1+N)$ is of the order $\min\{d, H\} \log(H/\varepsilon)$. This lower bound holds even for deterministic dynamics, and even when queries can be made at arbitrary points within the cube. Our algorithm achieves the upper bound even in the presence of stochastic transitions; it specifies how many decisions are to be simulated before intermediate values are stored on a grid. Furthermore, we derive corresponding bounds for the case where the error is measured as a fraction of the total range of possible returns.
\medskip
\noindent\textit{Keywords.} Bellman equations, Markov decision processes, generative models, query complexity, effective horizon.
\end{abstract}

\section{Introduction}

Suppose we can restart a simulator in any given state and choose one of two possible actions. What return can we expect, starting from the current state, if we act optimally? Since we are aiming for a single numerical value, it would be desirable to examine only a small portion of the state space.

A fixed decision rule can be evaluated by averaging the returns obtained from simulations. Determining the best rule, however, is more challenging. Consider a machine capable of producing one of two types of goods. On the following day, only one of these two goods can be sold-each with equal probability. A sale yields a return of one unit. If one decides on a good today, the average return is half a unit. If, instead, one waits to see what the demand is before making a choice, the return becomes one unit. Even with perfect estimates for a predetermined sequence of actions, this additional gain might be missed.

The Bellman principle allows us to compare current courses of action by assigning a value to each possible subsequent state. How many of these values must be calculated? A grid with ten points along each of the \(d\) coordinates contains \(10^d\) entries. While it is possible to avoid such a grid when starting from a specific state, the number of potential action sequences-even with deterministic transitions-reaches \(2^t\) over \(t\) time steps. Could a more targeted method avoid both types of computational burden?

The effective horizon corresponds to the present value obtained by collecting one unit at every time step. For a fixed, small absolute error, Theorem~\ref{thm:main} demonstrates that the computational effort grows as a power of this horizon. The exponent is proportional to the minimum of the horizon and the dimension of the state space.

\subsection{What previous bounds tell us}

The distinction between estimating a single value and learning an entire function is significant here. \citet{chow} examined grids with increasing resolution for discounted stochastic control. In finite models, \citet{azar} derived corresponding sample complexity bounds for learning all optimal action values, with an explicit dependence on the number of state-action pairs. For continuous states, deterministic transitions, and stochastic rewards, \citet{shah} combined tree search with interpolation to approximate values uniformly. Covering a large number of initial states can be extremely demanding; consequently, a lower bound for this task may offer little insight into any specific state.

Local planning can, in fact, avoid dependence on the total number of states \citep{kearns}. The same work illustrates how difficult it can be to locate a reward hidden at a leaf node of a binary tree. In the context of estimating the optimal value for a given state, \citet{grill} related the computational effort to the number of promising paths. Our research question is: how many alternatives can remain plausible when the system's dynamics must account for the distances between states?

Two lower bounds clarify this question. \citet{weisz} demonstrated an exponential dependence on the smaller of two values: the finite time horizon or the dimension of a given feature vector (where, in this context, the dimension refers to the number of coordinates of the state itself). The construction by \citet[Appendix~D]{maran} employs continuous actions as well as transitions that can repeatedly increase distances. We, by contrast, consider the case with two possible actions and assume that the distances do not increase on average.

At an algorithmic level, \citet{beck} examined the differences between successive approximations for discounted Bellman equations. They achieved a polynomial dependence on the inverse of the precision, provided that the discount factor remains sufficiently far from one. We employ this approach to simulate multiple decisions simultaneously. Under additional assumptions regarding transition densities, \citet{mesh} were able to demonstrate a polynomial dependence on the time horizon for problems with a finite horizon. Our simulation model, however, does not require density functions and allows for deterministic transitions.

\subsection{What we contribute}

These results leave open the optimal joint dependence of dimension, discount factor, and precision for a given initial state. We determine this-up to constants in the exponent-within a specific class of models. For the lower bound, we use actions to encode binary digits into the state coordinates. This makes a large number of states reachable, even though a single query can reveal only one possible change in the system's dynamics. Throughout this process, the reward function remains fixed and known. A second construction illustrates why repeated visits to a small region can be significant-even when a single visit would alter the total return by less than the permitted margin of error.

For the upper bound, we specify the frequency with which intermediate values are stored. While a larger spacing between stored values increases the cost per entry, it also reduces rounding errors, meaning that a coarser grid suffices. By comparing costs before the first simulation begins, one can derive a unified algorithm applicable to both scenarios. The choice of this spacing even influences the order of magnitude of the bound-particularly when the tolerance is defined as a fraction of the total range of possible returns.

\section{How the Bellman equation enters the problem}\label{sec:model}

Let \(d\ge2\) be an integer. In a given state \(s\) of the hypercube \(S=[0,1]^d\), the decision-maker chooses an action \(a\in\{0,1\}\), receives a known reward \(r(s,a)\in[0,1]\), and transitions to a new state, which is determined by the probability measure \(P_a(s,\cdot)\). These rules apply at every time step. We consider the Borel sets on the hypercube and assume that the rewards and transition measures are measurable with respect to the initial state.

A policy \(\pi\) is a measurable rule for selecting actions based on past observations. It may incorporate randomization. We denote the state and the action at time \(j\ge0\) by \(S_j\) and \(A_j\), respectively. Here, \(\Prob\) denotes probability, \(\E\) denotes the expected value, and \(\E_s^\pi\) denotes the expected value under policy \(\pi\) given an initial state \(S_0=s\). For a discount factor \(1/2\le\gamma<1\), the optimal value \(V^*\) and the effective horizon \(H\) are defined as follows:
\begin{equation}\label{eq:return}
V^*(s)=\sup_\pi \E_s^\pi\!\left[\sum_{j=0}^\infty \gamma^j r(S_j,A_j)\right],
\qquad H=\sum_{j=0}^\infty \gamma^j=\frac1{1-\gamma}.
\end{equation}
The normalized value \(U=V^*/H\) lies within the interval \([0,1]\). With a fixed strategy, one independently selects a time point \(\tau\) according to the distribution \(\Prob(\tau=j)=(1-\gamma)\gamma^j\) and records the reward obtained at that time. The expected value of this quantity corresponds to the normalized return of the strategy. Such a sampling process involves, on average, \(H-1\) state transitions, regardless of the dimension \(d\). What should be simulated when the optimal strategy is unknown?

\subsection{From one decision to a sequence}

The Bellman optimality principle \citep{bellman} states that, upon observing the next state, we can make optimal choices for the remaining decisions from that state onward. Let \(f\) be a bounded, measurable function that describes the normalized value of these decisions. We denote by \(P_af(s)\) the expected value with respect to \(P_a(s,\cdot)\). The Bellman operator \(\B\) adds the normalized reward to the discounted continuation value and selects the better action in each case. Formally:
\begin{equation}\label{eq:op}
(\B f)(s)=\max_{a\in\{0,1\}}
\left\{\frac{r(s,a)}{H}+\gamma P_af(s)\right\}.
\end{equation}
Applying \(\B\) twice means that the second maximization takes place in the observed subsequent state. This is precisely what enables the machine in our example to respond to demand. For a non-negative integer \(t\), let \(\B^t\) denote the \(t\)-fold application of the operator, with \(\B^0 f=f\). Starting from the zero function, backward induction yields the optimal normalized reward \(\B^t0\) for the first \(t\) time steps. In the event of a tie, the decision can be made uniquely (and measurably) in favor of action zero. The neglected reward is at most \(\gamma^t\), such that \(\B^t0\) converges uniformly to \(U\).

For a bounded function \(f\), we define the norm \(\norm f=\sup_{s\in S}|f(s)|\). Since the formation of expected values and the process of maximization preserve uniform error bounds, the following holds for bounded measurable functions \(f\) and \(g\):
\(\norm{\B f-\B g}\le\gamma\norm{f-g}\).
Taking the limit yields \(U=\B U\), with the inequality ensuring uniqueness. In the original units, this is expressed as:
\begin{equation}\label{eq:bellman}
V^*(s)=\max_{a\in\{0,1\}}\{r(s,a)+\gamma P_a V^*(s)\}.
\end{equation}
It is always optimal to choose the action that maximizes this value, as repeated application of the equation over \(t\) time steps leaves a residual term that is bounded from above by \(\gamma^t H\). Determining this maximum, however, requires comparing expected values based on the unknown value in future states.

\subsection{What the simulator reveals}

A generative model provides a subsequent state for any given state and action. This serves as the sole source of transition information available to the algorithm. The algorithm may draw upon previous results as well as an internal random number generator to determine which queries to make and when to terminate the process. We count only the calls to the simulator; arithmetic operations, memory accesses, and the computation of rewards are not included in this count.

We denote by \(\norm x\) the maximum absolute value of the components of a vector \(x\). For every action \(a\), we assume that \(r(\cdot, a)\) is 1-Lipschitz continuous. This means that the absolute difference between the rewards in states \(s\) and \(s'\) is at most \(\norm{s-s'}\). For probability distributions \(\mu\) and \(\nu\) on the unit cube, we consider all pairs of random variables \((X, Y)\) that follow these respective distributions. The corresponding Wasserstein distance \(W_1(\mu, \nu)\) is defined as the infimum of \(\E\norm{X-Y}\) over all such pairs. We assume that the transitions are non-expansive; that is, for all states \(s, s'\) and every action \(a\), the following holds:
\begin{equation}\label{eq:geometry}
W_1\big(P_a(s,\cdot),P_a(s',\cdot)\big)\le\norm{s-s'} .
\end{equation}
In the case of deterministic dynamics, this simply means that the mapping from a state to its subsequent state must be 1-Lipschitz continuous. In the stochastic case, the simulator is not required to produce coupled results.

If \(f\) is 1-Lipschitz continuous, then the difference between the expected values of \(f\) is at most as large as the average distance under any given coupling-and, consequently, at most as large as the infimum. It follows that \(P_af\) is also 1-Lipschitz continuous. The same applies to \(\mathcal{B}f\), given that \(1/H + \gamma = 1\). Taking the limit of \(\mathcal{B}^t0\) yields:
\begin{equation}\label{eq:Ulip}
|U(s)-U(s')|\le\norm{s-s'}.
\end{equation}
We will use this bound exclusively for the true value function. Values contained in an approximation table may be noisy, and their interpolation may exhibit discontinuities.

\section{How many calls are necessary?}\label{sec:main}

We seek the value \(V^*(0)\) at the origin. Let an absolute tolerance \(\varepsilon>0\) be given. An algorithm may choose its queries adaptively and terminate after a random number of calls. Its estimate \(\widehat v\) must satisfy the condition
\[
\Prob\bigl(\lvert\widehat v-V^*(0)\rvert\le\varepsilon\bigr)\ge 2/3
\]
for every model from Section~\ref{sec:model}. The probability accounts for both the draws from the simulator and the algorithm's own random choices. For any such algorithm, we consider the supremum of the expected number of calls across these models. Let \(N(d,H,\varepsilon)\) be the infimum of these costs over all admissible algorithms.

The following result identifies which of the two parameters appears in the exponent. Unless otherwise specified, we use the natural logarithm.

\Needspace{14\baselineskip}
\phantomsection
\addcontentsline{toc}{subsection}{Theorem 1}
\begin{theorem}\label{thm:main}
Consider the models with two actions from Section~\ref{sec:model} on \([0,1]^d\), with known \(1\)-Lipschitz continuous rewards in the interval \([0,1]\) and transitions satisfying condition \eqref{eq:geometry}. Let \(N(d,H,\varepsilon)\) be the minimax expected number of calls required to estimate \(V^*(0)\) with an absolute error of at most \(\varepsilon$, with a probability of at least \(2/3\). There exist universal constants \(c, C > 0\) such that for every integer \(d \ge 2\), every discount factor \(1/2 \le \gamma < 1\), and every tolerance \(0 < \varepsilon \le 1/32\)-given the choice of \(H = (1 - \gamma)^{-1}\) and \(D = \min\{d, H\}\)-the following holds:
\begin{equation}\label{eq:main}
cD\log(H/\varepsilon)
\ \le\ \log\bigl(1+N(d,H,\varepsilon)\bigr)
\ \le\ CD\log(H/\varepsilon).
\end{equation}
The lower bound holds even if the algorithm is aware that the transitions are deterministic and is permitted to query any arbitrary state and any arbitrary action. For the entire class, the algorithm described in Section~\ref{sec:switch} achieves this upper bound with a fixed number of queries and a success probability of at least \(3/4\).
\end{theorem}

To interpret \eqref{eq:main} in the context of the number of function evaluations, one considers \(H/\varepsilon\) raised to the power of \(cD\) or \(CD\). This provides lower and upper bounds for \(1+N\). For \(d\le H\), the exponent grows with \(d\)-an example of the well-known ``curse of dimensionality.'' For \(d\ge H\), by contrast, it grows with \(H\), which can be termed the ``curse of the horizon.'' If one of these two parameters is held constant, the exponent remains bounded. If, however, we set \(d=H=n\) (for an integer \(n\ge2\)), the logarithm of the computational cost-given a fixed tolerance-grows as \(n\log n\). This rules out the existence of a uniform polynomial bound in terms of \(d\), \(H\), and \(1/\varepsilon\).

Furthermore, a longer horizon increases the maximum possible return. Does the difficulty persist if a proportionally larger error is permitted? Let \(\eta>0\) be an error in \(U(0)\), and let \(\Nbar(d,H,\eta)\) denote the corresponding computational cost. Through scaling, we obtain \(\Nbar(d,H,\eta)=N(d,H,H\eta)\). Here, the symbol \(\asymp\) denotes equality up to positive universal constants. For \(0<\eta\le1/64\), we obtain:
\begin{equation}\label{eq:normalized}
\log\big(1+\Nbar(d,H,\eta)\big)
\ \asymp\ D\left(\log(1/\eta)+\log(H/D)\right).
\end{equation} 
For a fixed \(\eta\) and \(d=H=n\), the computational effort thus remains exponential in \(n\). If \(H\) is significantly larger than \(d\), the second term accounts for the effect of repeatedly revisiting a small region. Appendix~\ref{sec:periodic} contains the proof for this part of the lower bound. In the case of the original error-that is, \(\eta=\varepsilon/H\)-the first logarithm becomes \(\log(H/\varepsilon)\), which dominates the second term. Consequently, \eqref{eq:normalized} implies the statement \eqref{eq:main}.

It is helpful to first consider the simpler argument for Theorem~\ref{thm:main}. In Section~\ref{sec:lower}, various potential modifications to a deterministic system are constructed; furthermore, it is determined how many of these can be detected by a single query. Section~\ref{sec:switch} develops the algorithm and \hyperref[proof:main]{completes the proof}. The construction described in Appendix~\ref{sec:periodic} is required only for the sharper, normalized lower bound.

\section{How many different futures can one state hide?}\label{sec:lower}

A tree with a single rewarding path suggests a lower bound, but this gives rise to two problems. If we merely shift a reward between leaves at the same depth, the optimal value at the root may remain unchanged. An estimation rule for this value could then yield the correct result without the reward needing to be localized. Furthermore, if arbitrary state labels are assigned to the leaves, the example might violate our distance condition. We resolve the first problem by incorporating a model in which the reward is absent. We resolve the second problem by including past actions in the state coordinates.

\subsection{A way to count informative queries}

Consider a deterministic reference model and a family of \(M\) additional deterministic models, all of which yield the same known reward. Assume that the normalized value of each of these alternative models differs from that of the reference model by more than \(2\eta\). We stipulate that, for any single query, at most \(\ell\) of the alternative models produce a result that deviates from the result of the reference model (where \(\ell \ge 1\)). Let \(Q\) be the random variable representing the number of queries made to the reference model, and let \(\E_0\) be its expected value. Any algorithm that satisfies the success requirement must adhere to the following condition:
\begin{equation}\label{eq:count}
\E_0 Q\ \ge\ M/(3\ell).
\end{equation}

To see this, fix an alternative model and execute the algorithm for both this model and the reference model, using the same sequence of random choices for both. The two execution paths remain identical up to the first query for which the results differ. With a probability of at least \(1/3\), both estimates are correct-given that each estimate has a probability of being incorrect of at most \(1/3\). If this occurs, the outputs must necessarily differ. Consequently, the execution path involving the reference model performs a query that identifies (or distinguishes) the alternative model in question with a probability of at least \(1/3\). Summing these probabilities over all alternative models yields a total value of at least \(M/3\). Since at most \(\ell Q\) models can be distinguished in a single pass, \eqref{eq:count} is proven.

The crucial feature of this argument lies in where the counting takes place: we count the queries made during a single pass with the reference model-regardless of how the algorithm selects them. It suffices to examine the information content of an individual query at any given point within the cube.

\subsection{Recording actions as binary digits}

Use \(m\) coordinates for a vector \(x\) and an additional coordinate \(z\) for the current yield, where \(1\le m\le d-1\). Any unused coordinates are ignored and set to zero by the dynamics. The yield is always \(z\), regardless of the chosen action. The transition depends on a 1-Lipschitz continuous function \(g: [0,1]^m \to [0,1]\). For a given function \(g\), we define the subsequent state as
\begin{equation}\label{eq:digit}
F_a^g(x,z)=\left(\frac{x_m+a}{2},x_1,\ldots,x_{m-1},\max\{z,g(x)\}\right).
\end{equation}
Each output coordinate is 1-Lipschitz continuous with respect to the chosen metric. The final coordinate stores the maximum value of \(g\) encountered thus far. The first \(m\) coordinates evolve independently of this stored value.

To understand what kind of information can be stored in these coordinates, we examine their evolution over \(m\) steps. After \(m\) steps, each coordinate has returned to its original position, having been halved once and augmented by a new leading binary digit. The resulting transformation can be described as \(x\mapsto(x+w)/2\), where \(w\) is an arbitrary vector of zeros and ones of length \(m\). In the case of two coordinates, for example-starting from the zero vector and applying actions \(a_1, a_2, a_3, a_4\)-we obtain:
\[
x=\big((2a_4+a_2)/4,\ (2a_3+a_1)/4\big).
\] Each of the sixteen possible sequences leads to a distinct point. Generalizing this argument to an arbitrary positive integer \(k\), the vectors reachable from the zero vector after \(km\) actions form a grid. We denote this grid by \(G_k\) and the number of its points by \(|G_k|\). We have
\[
G_k=\{0,2^{-k},2\cdot 2^{-k},\ldots,1-2^{-k}\}^{m}
\quad\text{with}\quad |G_k|=2^{km}.
\]

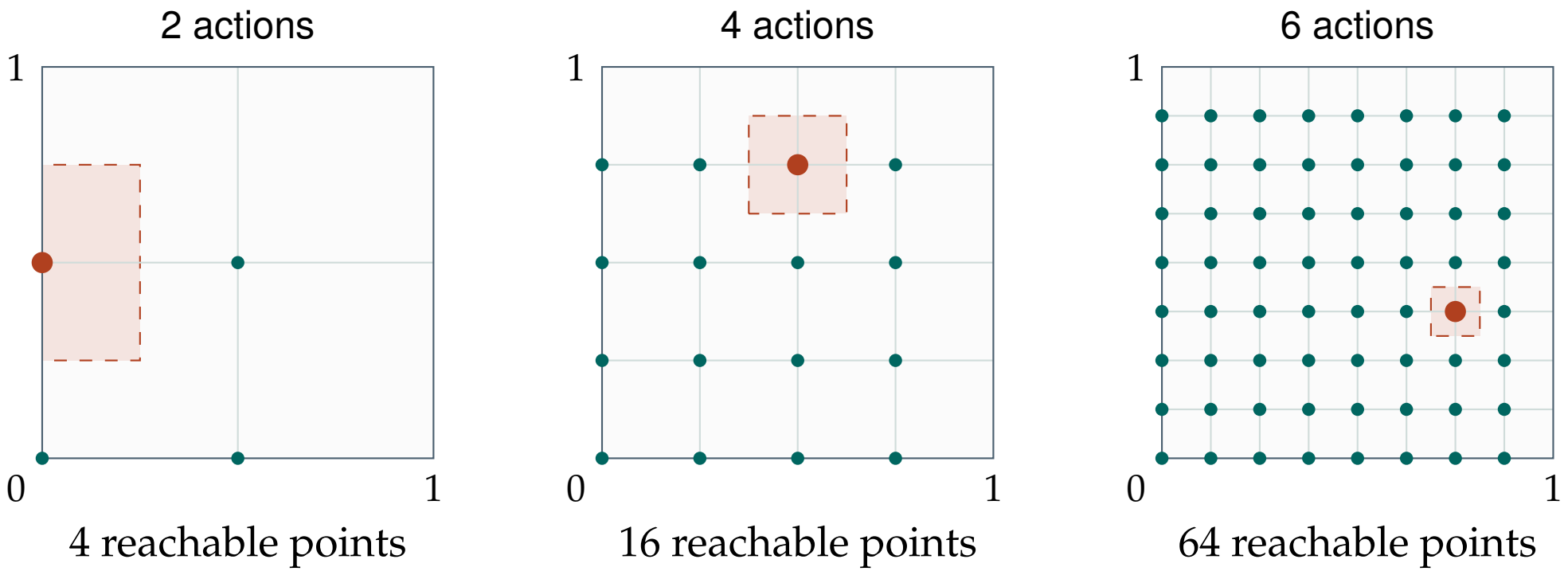
\begin{figure}[htbp]
\centering
\begin{tikzpicture}[x=1cm,y=1cm]
\foreach \p/\q/\steps/\num/\xx/\yy in {0/2/2/4/0/0.5,1/4/4/16/0.5/0.75,2/8/6/64/0.75/0.375}{
\begin{scope}[shift={(\p*4.65,0)},x=3.25cm,y=3.25cm]
\pgfmathtruncatemacro{\last}{\q-1}
\pgfmathsetmacro{\rad}{.5/\q}
\path[fill=black!1.5] (0,0) rectangle (1,1);
\begin{scope}
\clip (0,0) rectangle (1,1);
\fill[focus!14] (\xx-\rad,\yy-\rad) rectangle (\xx+\rad,\yy+\rad);
\draw[focus,dashed,thin] (\xx-\rad,\yy-\rad) rectangle (\xx+\rad,\yy+\rad);
\end{scope}
\foreach \i in {1,...,\last}{
\draw[linecol!55,thin] (\i/\q,0)--(\i/\q,1) (0,\i/\q)--(1,\i/\q);
}
\draw[muted,thin] (0,0) rectangle (1,1);
\foreach \i in {0,...,\last}{\foreach \j in {0,...,\last}{
 \fill[accent] (\i/\q,\j/\q) circle (1.55pt);
}}
\fill[focus] (\xx,\yy) circle (2.5pt);
\node[below left,font=\footnotesize] at (0,0) {0};
\node[below,font=\footnotesize] at (1,0) {1};
\node[left,font=\footnotesize] at (0,1) {1};
\node[above,font=\small\sffamily] at (.5,1.03) {\steps\ actions};
\node[below,font=\small] at (.5,-.13) {\num\ reachable points};
\end{scope}}
\end{tikzpicture}
\caption{Two coordinates record a growing number of decisions. Each panel shows all reachable points after the indicated number of actions. The red dot follows the sequence \(1,0,1,1,0,1\). The shaded square around it illustrates the region where a change in the transition can be detected. Adjacent squares can touch at their boundaries, where the change is zero.}
\label{fig:grid}
\end{figure}
\FloatBarrier

\subsection{Making one small change matter}

For any real number \(v\), let \(v_+ = \max\{v, 0\}\). We choose a radius \(h = 2^{-k-1}\), which corresponds to half the grid spacing. In the reference model, let \(g\) be zero everywhere. For each center \(u \in G_k\), we define an alternative by
\[
g_u(x) = \big(h - \|x - u\|\big)_+.
\]
This function takes the value \(h\) at the point \(u\) and vanishes at a distance of \(h\) or greater. It is 1-Lipschitz continuous. The regions where these functions take on positive values are pairwise disjoint, as illustrated in Figure~\ref{fig:grid}. Consequently, any query-regardless of the values assigned to the reward coordinate or the other, unused coordinates-can affect the outcome for at most one of these alternatives.

The reference value at the origin is zero. Let \(U_u\) be the normalized optimal value associated with alternative \(u\). A feasible sequence can reach \(u\) in \(km\) steps. After one additional step, the reward for all subsequent time points is at least \(h\). While the maximizing sequence may depend on \(u\), the estimation algorithm must operate without this information. The sum of the discounted rewards is given by
\begin{equation}\label{eq:gap}
U_u(0) \ge \gamma^{km+1}h.
\end{equation}

We must now weigh two types of losses against each other. Each additional digit halves the magnitude of the change but requires \(m\) additional steps. If too many coordinates are used simultaneously, the effect of discounting renders the change undetectable. We use \(\lfloor v\rfloor\) and \(\lceil v\rceil\) to denote the floor and ceiling of a number \(v\), respectively-that is, rounding \(v\) down or up to the nearest integer. For \(0<\eta\le1/64\), we choose
\[
m=\min\{d,\lfloor H\rfloor\}-1,\qquad
k=\left\lfloor\frac{\log_2(1/\eta)}6\right\rfloor .
\]
Both integers are positive. Since \(km+1\le kH\), the delay costs amount to at most a factor of four per digit. In fact, \(\gamma^H\ge 1/4\), which follows from the estimate \(\log(1-v)\ge -v\log 4\) for \(0\le v\le 1/2\), evaluated at \(v=1/H\). From \eqref{eq:gap}, it follows that:
\[
U_u(0)\ge 2^{-3k-1}\ge\tfrac12\sqrt{\eta}\ge 4\eta .
\]
Consequently, all \(2^{km}\) alternatives must be distinguished from the reference. Substituting \(\ell=1\) into \eqref{eq:count} and taking into account that \(m\ge D/3\) and \(k\ge\log_2(1/\eta)/12\), we obtain:
\begin{equation}\label{eq:lower}
\Nbar(d,H,\eta)\ge\frac{2^{km}}{3}
\ge\frac13(1/\eta)^{D/36}.
\end{equation}

The costs specified in \eqref{eq:lower} arise even though every transition can be observed precisely. The difficulty lies in determining whether a change in the current value has occurred at any of the many possible locations. How can a small change be significant when accuracy is measured on the scale of the total return? In the example above, the return can increase at most up to the level of the hidden peak. Regarding the second term in \eqref{eq:normalized}, Appendix \ref{sec:periodic} ensures that a small increment is gained with each visit. By repeating a pattern of actions, the state approaches a periodic sequence of points. Patterns that cannot be transformed into one another via a cyclic shift result in disjoint sets of points. Only one of these sets yields increments. A slight contraction of the state coordinates creates room for an increase in the return without violating \eqref{eq:geometry}. Even queries that lie outside these trajectories allow for the differentiation of at most \(d\) alternatives. Counting the patterns then results in a logarithmic complexity on the order of at least \(d\log(H/d)\), provided that \(H/d\) is large.

\section{When should we store intermediate values?}\label{sec:switch}

When only a few coordinates are available, \eqref{eq:Ulip} allows us to reuse values that have already been computed for nearby points. In the case of a short horizon, we can look into the future directly from the origin. To combine these approaches, we group successive Bellman steps into a \emph{block} and store a table only between these blocks.

\subsection{The cost of looking ahead from one state}\label{sec:local}

Let \(f\) be a known measurable extension with values in \([0,1]\), such as a pre-existing table. We wish to estimate \(\B^t f(s)\) for a positive integer \(t\). For a single step, we could compute the mean of \(f\) over independent successor states for each action. If one were to use the same sample size recursively at each step, the total sample size would correspond to the \(t\)-th power of that value.

Instead-following \citet{beck}-we compute the mean of many coarse estimates and use fewer samples for subsequent corrections. In each correction, two estimates for the same successor state are subtracted from one another; otherwise, a change in the state could mask a small correction. Before the maximum is taken, the expected differences cancel each other out in pairs, leaving only the most precise approximation.

For a tolerance \(0<\delta<1\) and a planned total number of \(K\ge1\) estimates (excluding internal calls), we denote the result by \(\est(t,f,s,\delta,K)\) and the associated query costs by \(A(t,\delta,K)\). Here, \(O(g)\) denotes a quantity whose absolute value is bounded from above by the product of a universal constant and a positive expression \(g\). By employing new simulations-even when pre-existing tables are available-Appendix~\ref{sec:sampler} provides an estimate within the interval \([0,1]\) that satisfies the following:
\begin{align}
\Prob\!\left(\left|\est(t,f,s,\delta,K)-\B^t f(s)\right|>\delta\right)
&\le \frac{1}{4K}, \label{eq:confidence}\\
A(t,\delta,K)
&\le \exp\!\big(O(t+\log(1/\delta))\big)\log(4K). \label{eq:costlocal}
\end{align}
The sum within the exponent is crucial here. For blocks of at least two decisions and an integer-valued approximation degree \(n\ge1\), the recursive estimator exhibits a root-mean-square error of at most \(4^t2^{-n}\), while a single instance requires at most \(128^n\) calls. Consequently, \(2t+\lceil\log_2(2/\delta)\rceil\) levels are sufficient to achieve a constant success probability; the use of the median provides the confidence factor. The exponent of \(1/\delta\) is independent of \(t\). For a single decision, we employ a simpler mean for each action. In both cases, the exact number of queries can be calculated without resorting to sampling methods.

Furthermore, in Appendix~\ref{sec:comparison}, this local cost bound is derived from the results of \citet{beck} for the case of a fixed discount factor. In the next step, we relate these costs to the number of states whose values must be stored.

\subsection{Choosing the block length and the grid together}

We work with an accuracy of \(\eta\) (\(0<\eta\le1/64\)) and set \(\eta=\varepsilon/H\) for the standard error. The final decision step merely compares known rewards. Let \(f_0\) be their value, and let \(T\) be the number of additional decision steps required to bound the neglected remainder term by \(\eta/2\). Thus, we have:
\begin{equation}\label{eq:trunc}
f_0(s)=\max_a r(s,a)/H,\qquad
T=\left\lceil\frac{\log(2/\eta)}{\log(1/\gamma)}\right\rceil-1 .
\end{equation}
Indeed, it holds that \(\norm{\B^T f_0-U}\le\gamma^{T+1}\le\eta/2\). For any integer block length \(1\le b\le T\), let \(Q_b\) denote the total query cost. For \(b=T\), we estimate \(\B^T f_0(0)\) directly, allocating the remaining tolerance budget to a single estimate. This incurs a cost of
\begin{equation}\label{eq:direct}
Q_T=A(T,\eta/2,1).
\end{equation}
For \(b<T\), we store intermediate values on a grid. Why does a longer block allow for storing fewer values? Each complete block reduces previous errors by a factor of \(\gamma^b\). If we allow an error of \(\delta\) for the estimation and \(\delta\) for the rounding at each update, the total cost incurred is at most \(2\delta/(1-\gamma^b)\). Setting this equal to \(\eta/2\), we obtain:
\begin{equation}\label{eq:delta}
\delta=\eta(1-\gamma^b)/4 .
\end{equation}
Longer blocks therefore allow for coarser grids. We divide each coordinate into \(q=\lceil 1/(2\delta)\rceil\) intervals of equal size. Let \(G\) be the grid consisting of the \(M=q^d\) midpoints of these cells. We denote by \(\Pi(s)\) a nearest midpoint, with the smaller value being chosen in the event of a tie. Since \(\norm{s-\Pi(s)}\le1/(2q)\le\delta\) holds, the actual values differ by at most \(\delta$, in accordance with \eqref{eq:Ulip}.

There are \(J=\lceil T/b\rceil\) rounds. We begin with \(u=T-(J-1)b\) steps and subsequently perform \(b\) steps in each round. The potentially shorter block is handled first in the calculation, as it represents the decisions furthest in the future. Each error is discounted by a full block at the next update.

The entire grid is required only for the first \(J-1\) rounds; for the final round, the origin suffices. This results in a total of \(K=(J-1)M+1\) estimates-the first \(M\) values correspond to a length of \(u\), while the remaining values correspond to a length of \(b\). Thus, we have:
\begin{equation}\label{eq:gridcost}
Q_b=M A(u,\delta,K)+\big((J-2)M+1\big)A(b,\delta,K).
\end{equation}

Consider, for example, \(T=19\) and \(b=8\). The chosen order of calculation results in three blocks with lengths of 3, 8, and 8. The first table estimates the value of three decisions, with \(f_0\) serving as a continuation. The second table considers a horizon of eight decisions, drawing upon the value determined in the first table for the resulting state. The final calculation begins at the origin and, utilizing the second table, considers a horizon of eight decisions. Since the first table represents the decisions furthest into the future, its errors are discounted across all sixteen preceding decisions.

\Needspace{26\baselineskip}
\subsection{A single rule for both regimes}

We can compare the counts before any simulation using the recurrence in Appendix~\ref{sec:sampler}. For each grid round \(j\), let \(t_j\) be its length, \(v_j\) its table and \(f_j\) the function obtained by reading the nearest entry. Write \(y\) for the normalized answer.

\begin{center}
\begin{minipage}{.97\linewidth}
\hrule\smallskip
\setlength{\parskip}{3.4pt}
\algline{1}{Compute \(f_0,T\) from \eqref{eq:trunc}. Compare \(Q_1,\ldots,Q_T\) and take the largest \(b\) attaining their minimum.}
\algline{2}{If \(b=T\), set \(y=\est(T,f_0,0,\eta/2,1)\) and go to step 7.}
\algline{3}{Construct the grid for the chosen \(b\). Use that candidate's \(\delta,J,u,K\).}
\algline{4}{For \(j=1,\ldots,J-1\), set \(t_j=u\) for \(j=1\) and \(t_j=b\) otherwise. Carry out step 5 for this round.}
\algline{5}{\quad For every \(x\in G\), set \(v_j(x)=\est(t_j,f_{j-1},x,\delta,K)\). Once all entries are complete, set \(f_j(s)=v_j(\Pi(s))\) for all \(s\).}
\algline{6}{After the last table, set \(y=\est(b,f_{J-1},0,\delta,K)\).}
\algline{7}{Return \(Hy\) for ordinary error, or \(y\) for normalized error.}
\smallskip\hrule
\end{minipage}
\end{center}

Only the chosen schedule is run. Each update reads a fixed previous table, so two tables suffice. Looking up an old value never restarts its simulation.

\subsection{Why the answer is accurate}\label{sec:accuracy}

According to \eqref{eq:confidence}, each of the \(K\) estimates fails with a conditional probability of at most \(1/(4K)\). With a probability of at least \(3/4\), all estimates remain within their respective tolerance limits. In the ``direct lookahead'' approach, the estimation and the truncation each contribute at most \(\eta/2\) to the error.

For a given grid, let \(E_j = \norm{f_j - U}\) for \(0 \le j < J\). We have \(E_0 \le \gamma\), since \(f_0 = \mathbf{0}\) and \(U = \mathbf{U}\). We define \(E_J = |y - U(0)|\) and \(t_J = b\). The simulation adds at most \(\delta\) to the error at each grid point. Replacing the preceding continuation with \(U\) introduces an error of at most \(\gamma^{t_j} E_{j-1}\). Rounding the state, as per \eqref{eq:Ulip}, results in an additional error of \(\delta\); this does not apply to the final step. Thus, we have \(E_j \le \gamma^{t_j} E_{j-1} + 2\delta\). Since the lengths sum to \(T\) and every block after the first has length \(b\), it follows that:
\[
E_J \le \gamma^{T+1} + 2\delta \sum_{i=0}^{J-1} \gamma^{bi}
\le \frac{\eta}{2} + \frac{2\delta}{1 - \gamma^b} = \eta.
\]
Only the true value is required to be regular. Although noisy entries may fluctuate significantly, their maximum error nonetheless decreases over the course of the subsequent block.

\subsection{Why the cost has the required exponent}\label{sec:cost}

Let \(Q_{\mathrm{alg}}=\min_{1\le b\le T}Q_b\) be the number of queries performed by this procedure. To obtain an upper bound for this value, it suffices to specify a suitable candidate within each range. The inequalities \(1/H\le\log(1/\gamma)\le2/H\) are derived by integrating \(1/(1-v)\) over the interval from zero to \(1/H\). Given that \(\eta\le1/64\), it follows that \(H<T\le H\log(2/\eta)\).

For the case \(d\ge H\), we employ the direct candidate for comparison. From \eqref{eq:costlocal} and \eqref{eq:direct}, we obtain:
\[
\log(1+Q_{\mathrm{alg}})\le\log(1+Q_T)=O\big(H\log(1/\eta)\big).
\]
The budget \(Q_T\) required for the direct approach is independent of the dimension, although reading out a simulated state in higher dimensions may entail a greater arithmetic cost.

For the case \(d\le H\), we consider \(b=d\). Since \(1-\gamma^d\ge1-\exp(-d/H)\ge d/(2H)\), we can use a step size on the order of \(d\eta/H\). To illustrate the advantage, we set \(H=2d\) for a fixed \(\eta\). If one were to round after every step in \eqref{eq:delta}, the number of intervals would be on the order of \(d\) per coordinate. By rounding only after every \(d\) steps, this number is reduced to a bounded value. The logarithm of the grid size thus decreases from the order of \(d\log d\) to the order of \(d\).

For the calculation, we set \(L_0=H/(d\eta)\). Then, the following hold: \(\delta^{-1}\le8L_0\), \(M\le(8L_0)^d\), and \(J\le1+(H/d)\log(2/\eta)=O(L_0)\). It follows that \(\log K=O(d\log L_0)\). Each block has a length of at most \(d\). Summing \eqref{eq:costlocal} over the \(K\) estimates yields
\[
Q_{\mathrm{alg}}\le Q_d\le
K\exp\!\big(O(d+\log L_0)\big)\log(4K)
=\exp\!\big(O(d\log L_0)\big).
\]
Combining these two cases provides the upper bound in \eqref{eq:normalized}. We now return to the original reward units and integrate the two parts of the argument.

\Needspace{12\baselineskip}
\phantomsection\label{proof:main}
\addcontentsline{toc}{subsubsection}{Proof of Theorem 1}
\begin{proof}[Proof of Theorem~\ref{thm:main}]
Let \(\eta=\varepsilon/H\). Since \(H\ge2\) and \(\varepsilon\le1/32\), it follows that \(0<\eta\le1/64\); thus, both constructions are applicable. For the lower bound, \eqref{eq:lower} yields
\[
N(d,H,\varepsilon)=\Nbar(d,H,\eta)
\ge \tfrac13(H/\varepsilon)^{D/36}.
\]
Using the inequality \(1+v/3\ge v^{1/3}\) for \(v\ge1\), we obtain the left-hand side of \eqref{eq:main} with \(c=1/108\). All models employed in the derivation of this inequality are based on deterministic transitions.

For the upper bound, the schedule is determined prior to the first sampling step, such that the number of queries \(Q_{\mathrm{alg}}\) is fixed. Section~\ref{sec:accuracy} demonstrates that, following a scaling adjustment, the probability of success is at least \(3/4\); consequently, \(N(d,H,\varepsilon)\le Q_{\mathrm{alg}}\). For a suitable universal constant \(C_0>0\), the two estimates for the budget yield:
\[
\log(1+Q_{\mathrm{alg}})
\le C_0 D\bigl(\log(H/\varepsilon)+\log(H/D)\bigr)
\le 2C_0 D\log(H/\varepsilon),
\]
given that \(1\le H/D\le H/\varepsilon\). This establishes the right-hand side of \eqref{eq:main} with \(C=2C_0\).

\end{proof}

The proof compares only two candidates. In the low-dimensional regime, it suffices to store a table every \(d\) steps. In the other regime, we can perform simulations starting directly from the origin. Since the algorithm compares all block lengths, it can also benefit from a choice that lies somewhere in between.

\section{Where the switch occurs}\label{sec:cross}

We keep \(H\) and \(\eta\) fixed. At a certain dimension, the algorithm switches to direct simulation. The computational cost of the direct approach is independent of \(d\). For a fixed \(b<T\), the number of lattice points \(q^d\) increases strictly monotonically with \(d\). The number of samples per estimate, as described in Appendix~\ref{sec:sampler}, is a non-decreasing function of \(K\). Consequently, each lattice budget grows strictly monotonically and without bound; this also applies to the smallest of the finitely many lattice budgets.

Let \(d_{\mathrm{sw}}\) be the first integer dimension (with \(d_{\mathrm{sw}} \ge 2\)) at which the computational cost of the direct approach is no greater than the corresponding lattice budget. We claim that \(d_{\mathrm{sw}} \asymp H\), with this relationship holding uniformly across all admissible tolerances. The direct construction in Appendix~\ref{sec:sampler} yields \(\log Q_T \asymp H \log(1/\eta)\). According to \eqref{eq:delta}, each lattice contains at least \((2/\eta)^d\) points, from which it follows that \(d_{\mathrm{sw}} = O(H)\).

For the other direction, we consider \(d \le H\) and set \(x = d/H\). The bound derived in Section~\ref{sec:switch} for \(b=d\) implies-for a suitable numerical constant \(C_1 > 0\)?the following relationship:
\[
\frac{\log Q_d}{\log Q_T}
\le C_1 x\left(1+\frac{\log(1/x)}{\log(1/\eta)}\right)
\le C_1 x\left(1+\frac{\log(1/x)}{\log 64}\right).
\] 
As \(x\) approaches zero, this bound also approaches the value zero. Thus, a grid is more cost-effective when the ratio of dimension to time horizon is sufficiently small?and this holds uniformly with respect to the tolerance. This proves that \(d_{\mathrm{sw}} \asymp H\).

How large can the constant be? Let \(\gamma=3/4\) and \(\varepsilon=1/32\); this yields \(H=4\), \(\eta=1/128\), and \(T=19\). Table~\ref{tab:switch} shows the base-10 logarithms of the budgets.

\begin{table}[htbp]
\centering
\caption{Choosing a block length for the same discount and tolerance at six dimensions. The grid column minimizes the count over \(1\le b<T\). The direct option always uses \(T=19\).}
\label{tab:switch}
\small
\renewcommand{\arraystretch}{1.1}
\begin{tabular}{@{}rrrrl@{}}
\toprule
Dimension & Best grid length & \multicolumn{2}{c}{Logarithm of calls} & Choice\\
\cmidrule(lr){3-4}
\(d\)&\(b\)&Grid&Direct&\\
\midrule
2  & 1  & 14.939 & 73.805 & Grid\\
4  & 1  & 21.193 & 73.805 & Grid\\
8  & 1  & 33.497 & 73.805 & Grid\\
20 & 1  & 69.993 & 73.805 & Grid\\
21 & 17 & 73.005 & 73.805 & Grid\\
22 & 17 & 74.698 & 73.805 & Direct\\
\bottomrule
\end{tabular}
\end{table}
\FloatBarrier

At dimension 20 we store a table after each step except the last. At 21 we build one table for two steps beyond \(f_0\) and then look ahead 17 steps from the origin. At 22 even that table costs too much. The exact threshold depends on the implementation. These counts come from \eqref{eq:direct}, \eqref{eq:gridcost} and \eqref{eq:counts}, without running the simulations themselves.

\Needspace{17\baselineskip}
\section{Discussion}

The same distance condition accounts for both bounds. A single table entry can serve for many nearby states. Nevertheless, the system can capture enough decisions to reach many disjoint regions before the change in reward-due to discounting-becomes negligible. Given a fixed, normalized error and a large \(H/d\) ratio, repeated visits cause small changes to accumulate-much like the rounding errors in \eqref{eq:delta}.

The guarantee applies to the value at a specific state. Learning a policy for every state may require more information. For an individual value, the bounds agree up to constants in the exponent. The smallest budget in Table~\ref{tab:switch} goes well beyond routine computation. Is it possible, through simulations, to determine when two actions lead to sufficiently similar future trajectories, such that the same estimate can be safely reused?

\medskip
\appendix
\section{Estimating several decisions from one starting state}\label{sec:sampler}

We present the promised implementation of \(\est\). This is done for two reasons: first, the same cost bound applies to any continuation table with values in the interval \([0,1]\); second, the choice between a grid-based approach and direct lookahead becomes reproducible. We employ a version based on the differences between successive approximation stages, as described in \citet[Eq.~(107)]{beck}.

Consider a measurable terminal value function \(f\) such that \(0\le f\le1\). For any non-negative integer \(t\), let \(w_t=\B^t f\) denote the exact value when \(t\) decisions remain. All statements can be framed conditional on the existing table, meaning \(f\) is treated as fixed. We use two integer indices: the first, \(t\), counts the number of decisions, while the second, \(n\), controls the precision of the estimate for these decisions. Increasing \(n\) leaves the target value \(w_t\) unchanged.

\subsection{Constructing the Estimate}

For non-negative integers \(t\) and \(n\), let \(Y_{t,n}(s)\) denote a stochastic approximation in state \(s\). We set \(Y_{t,0}=0\) for all \(t\ge0\), and \(Y_{0,n}=f\) for \(n\ge1\). For \(t\ge1\) and \(n=1\), we select the superior immediate, normalized reward without performing any simulation. For \(t\ge1\) and \(n\ge2\), we estimate the value for each action separately. We fix an action \(a\) and a level \(\ell\) between 1 and \(n-1\). Each sample begins with a new successor state \(X\), drawn from \(s\) by applying action \(a\). Based on this successor state, we compute the difference
\[
\Delta_\ell=Y_{t-1,\ell}^{+}(X)-Y_{t-1,\ell-1}^{-}(X).
\]
The superscripts denote two independent recursive calculations, both performed conditional on the same successor state \(X\). Following this initial shared transition, separate simulations are carried out for each. At higher levels, both calculations provide a very accurate approximation of \(w_{t-1}(X)\), such that their difference should be small. At the lowest level, the second term is simply zero.

At level \(\ell\), use a total of \(m_\ell=16^{n-\ell}\) independent copies of this difference, with each copy starting from its own realization of \(X\). Let \(\overline\Delta_{a,\ell}\) denote their mean (given the initial state). Draw separate samples for each combination of action and level. Define
\begin{equation}\label{eq:ml}
Y_{t,n}(s)=
\max_{a\in\{0,1\}}\left\{\frac{r(s,a)}H+
\gamma\sum_{\ell=1}^{n-1}\overline\Delta_{a,\ell}\right\},
\end{equation}
where the sum is defined as zero for \(n=1\). This completes the recursion. The large sample sizes occur at the ``favorable'' (computationally inexpensive) lower levels. Why sum up successive differences? If the expected value is calculated prior to the maximum operation, the expected value at a lower level cancels out with the corresponding term at the next higher level. All that remains is the expected value at level \(n-1\), as the term for level zero drops out. However, the maximum operation can still introduce a bias (systematic error). In the following calculation, we first estimate the error for each action and subsequently account for the effect introduced by the maximum operation.

\subsection{The error of one copy}

For a random variable \(Z\), let \(\rms{Z} = (\E|Z|^2)^{1/2}\). Let \(e_{t,n}\) be the supremum over \(s\) of \(\rms{Y_{t,n}(s) - w_t(s)}\). We will show that
\begin{equation}\label{eq:rms}
e_{t,n} \le 4^t 2^{-n}.
\end{equation}
This implies that adding two levels is sufficient to compensate for an additional decision within this bound. Crucially, the number of levels grows additively with the depth and the logarithm of the required precision.

The cases \(t=0\) and \(n=0\) follow from the definitions and the fact that \(0 \le w_t \le 1\). Assume that the estimate holds for \(t-1\) decisions at each level. For \(n \ge 1\), let \(B_0 = 4^{t-1} 2^{-n}\). In the expression within the maximum for action \(a\), replacing the expectations with the mean of \(Y_{t-1,n-1}(X)\) introduces an error; the difference between its expectation and the mean of \(w_{t-1}(X)\) is at most \(e_{t-1,n-1}\). Consequently, the absolute bias for this action?including the factor \(\gamma\)?is at most \(2B_0\).

For the variance, subtract the common target \(w_{t-1}(X)\) from both terms of \(\Delta_\ell\). By the triangle inequality and the inductive bound, we have:
\[
\rms{\Delta_\ell}
\le e_{t-1,\ell}+e_{t-1,\ell-1}
\le 3\cdot 4^{t-1}2^{-\ell}.
\]
The variance of each average is bounded by the square of the right-hand side divided by its sample size. Due to independence across levels and the fact that \(\gamma\le1\), the variance of the action estimate is at most
\[
\sum_{\ell=1}^{n-1}
\frac{9\cdot 4^{2(t-1)}4^{-\ell}}{16^{n-\ell}}
\le 9 B_0^2\sum_{j=1}^\infty4^{-j}=3B_0^2 .
\]
Adding a squared bias term yields at most \(7B_0^2\) for a given action. The square of the difference between two maxima is bounded by the sum of the squared differences of the corresponding entries. For two actions, this results in
\(e_{t,n}^2\le14B_0^2\le16B_0^2\), which proves \eqref{eq:rms}.

\subsection{Counting each simulator call}

Let \(C(t,n)\) be the number of calls made during an evaluation of \eqref{eq:ml}. Reading \(f\) and evaluating the reward are cost-free; thus, \(C(0,n)=C(t,0)=C(t,1)=0\). For \(t\ge1\) and \(n\ge2\), we have
\begin{equation}\label{eq:rec}
C(t,n)=2\sum_{\ell=1}^{n-1}16^{n-\ell}
\big[1+C(t-1,\ell)+C(t-1,\ell-1)\big].
\end{equation}
The factor of two accounts for the actions, and the term of one accounts for the common successor. The remaining terms represent the two independent continuations.

Induction on \(n\) shows that \(C(t,n)\le128^n\), uniformly in \(t\). Indeed, substituting the inductive bounds into \eqref{eq:rec} and using the inequality \(1+128^\ell+128^{\ell-1}\le2\cdot128^\ell\) yields:
\[
C(t,n)\le4\cdot128^n\sum_{j=1}^{\infty}8^{-j}\le128^n.
\]
To compare exact counts, one can fill in the table from left to right while retaining the values from the previous row. Subtracting 16 times the sum for \(C(t,n)\) from the sum for \(C(t,n+1)\) yields, for \(t,n\ge1\):
\[
C(t,n+1)=16C(t,n)+32\big[1+C(t-1,n)+C(t-1,n-1)\big].
\]
This identity is also useful in cases where performing a full simulation is not feasible.

\subsection{From one copy to a reliable answer}

We now specify the estimator used in Section~\ref{sec:local}. For a block consisting of at least two decisions, we denote the chosen level by \(n(t,\delta)\) and set
\[
n(t,\delta)=2t+\left\lceil\log_2(2/\delta)\right\rceil .
\]
According to \eqref{eq:rms}, a single instance has a mean squared error of at most \(\delta/2\). The probability that the absolute error exceeds \(\delta\) is-applying Markov's inequality to the squared error?at most \(1/4\). For \(K=1\), we use exactly one instance. For \(K>1\), we choose the number of instances to be the smallest odd integer that is at least \(8\log(4K)\). We denote this number by \(R(K)\), where \(R(1)=1\).

As our final result, we take the median of these independent instances, with any values falling outside the interval \([0,1]\) replaced by the nearest endpoint. This final step can only serve to reduce the error. All internal recursive estimates in \eqref{eq:ml} remain unchanged. For \(K>1\), an inaccurate median can only occur if at least half of the instances are erroneous. Applying Hoeffding's inequality \citep{hoeffding} to the independent error indicators yields a probability of at most \(\exp(-R(K)/8)\le1/(4K)\).

For a block consisting of only a single decision, it is simpler to estimate both expected values directly. For the state under consideration, we use
\[
m_{\mathrm{dir}}=\left\lceil\frac{\gamma^2\log(16K)}{2\delta^2}\right\rceil
\]
independent samples of successor states for each action. We replace \(P_af(s)\) in \eqref{eq:op} with the average of \(f\) over these successor states and return the resulting maximum. Since \(f\) lies within the interval \([0,1]\), Hoeffding's inequality provides a bound on the error probability for these averages:
\(4\exp(-2m_{\mathrm{dir}}\delta^2/\gamma^2)\le1/(4K)\). This shortcut may only be used when the block under consideration has a length of one. For internal calls involving longer blocks, the procedure defined in \eqref{eq:ml} is always followed.

This proves \eqref{eq:confidence} and establishes the exact counts used in the switching rule:
\begin{equation}\label{eq:counts}
A(t,\delta,K)=
\begin{cases}
2m_{\mathrm{dir}}, & t=1,\\
R(K)\,C(t,n(t,\delta)), & t\ge2.
\end{cases}
\end{equation}
The bound \(C(t,n)\le128^n\) leads to \eqref{eq:costlocal}. For the direct candidate, the first term in \eqref{eq:rec} alone incurs a cost of at least \(2\cdot16^{n-1}\), where \(n=n(T,\eta/2)\). Since \(T\asymp H\log(1/\eta)\), this proves the estimate for \(\log Q_T\) used in Section~\ref{sec:cross}. The lower bound provided here describes the cost of this specific recursion. A lower bound applicable to arbitrary algorithms was derived independently in Section~\ref{sec:lower}.

\subsection{How the fixed-discount estimate applies here}\label{sec:comparison}

The cost structure specified in \eqref{eq:costlocal} can also be derived from \citet[Corollary 4.2]{beck}. We mention this to distinguish the underlying approximation approach from the block structure chosen here. In an auxiliary problem, the time step and the preceding actions are captured alongside the state, employing a discount factor of \(1/2\). At time \(j<t\), costs of \(2^{j-t}\gamma^j r(s,a)/H\) are incurred. At time \(t\), costs of \(\gamma^t f(s)\) are incurred, after which all payments cease. The rewards are bounded by one. With a discount factor of \(1/2\) applied from time zero, the original block value-multiplied by \(2^{-t}\)-is obtained for any initial state.

The cited result provides a bound on the maximum error across all action values; taking the maximum remains within this bound. A root mean squared error of \(2^{-t}\delta/2\) for the auxiliary problem results in an error of at most \(\delta\) in the original problem?with a probability of at least \(3/4\). For a fixed discount factor, the cited bound is a polynomial in the reciprocal of this (smaller) tolerance. By taking the median of several independent results, one obtains the logarithmic confidence factor that appears in \eqref{eq:costlocal}.

One detail concerns the information incorporated into this auxiliary calculation. According to \citet[Eq. (107)]{beck}, a single random transition mapping can be used for different branches of the calculation. Within each mapping, independent random values are assigned to the respective sequences of past actions and the subsequent action. The index of the mapping determines the levels and sample numbers along the path from the root, while the action sequence dictates the remaining branching decisions. In this way, each combination of mapping, action sequence, and next action is evaluated only once for a given state. The initial evaluation requires a standard call to the simulator; for subsequent repetitions, the previously obtained result can be retrieved. The recording of past actions has no influence on the block value. The estimate for the case of bounded returns is valid uniformly across the extended state space.

\section{Why repeated visits matter at normalized accuracy}\label{sec:periodic}

The first example in Section~\ref{sec:lower} relies on a single encounter. Once the state enters a small region, a change in the value \(h\) results in a payoff of at least \(h\) at every future time step. Given a fixed normalized precision, this approach reaches a limit; the effect of a single encounter in this example is at most \(h\), even if one waits indefinitely.

To obtain the second term in \eqref{eq:normalized}, we allow the visits themselves to accumulate. By repeating a specific pattern of actions, the state can be brought into the vicinity of a periodic sequence of points. If this sequence corresponds to the one hidden within the model, each visit contributes a small amount to the total payoff. A long time horizon provides sufficient time to accumulate a significant payoff, even if an individual increment is difficult to detect. Two aspects must be considered here: the increments must satisfy the separation condition, and any queries made outside the set of states reached by the controller must yield no information.

Let \(D=\min\{d,H\}\). The goal is to establish a lower bound on the logarithm of the cost that is proportional to \(D\log(H/D)\). This term vanishes if \(d\ge H\). In the case where \(d<H\), we set \(p=\lfloor d/2\rfloor\) and define \(R_0=H/p\) as the number of effective time steps per coordinate pair in the construction that follows. If \(R_0<2^{16}\), then \(d\log(H/d)\le16d\log 2\); this case is already covered by \eqref{eq:lower}, given that \(\eta\le1/64\). We can therefore assume that \(R_0\ge2^{16}\). This high numerical threshold simplifies the estimates.

\subsection{Scope for many small increments}

We introduce a vector \(x\) with \(p\) coordinates, as well as a yield level \(z\). To make it easier to control the distances, we represent each coordinate of \(x\) using two coordinates of the state. Let \(a_0=1/8\) and \(\rho=2^{-1/p}\), such that \(\rho^p=1/2\). We assume \(0\le z\le2a_0\) and restrict \(x\) to the rectangular box defined by
\[
|x_{p-j}|\le a_0\rho^j,\qquad j=0,\ldots,p-1.
\]
Let \(y\) be the corresponding state within the original cube. The associated coordinate pair with index \(i=1,\ldots,p\) is defined by
\[
y_i^+=5a_0+z+x_i,\qquad y_i^-=5a_0+z-x_i.
\]
If a coordinate remains unused, it is set to zero. All specified coordinates lie within the interval \([1/2,1]\). The pair determines \(x_i\) via its difference and \(z\) via its mean value. For any two states \(y\) and \(y'\) from this set, the larger of the two absolute changes in the pair \(i\) is given by \(|z-z'|+|x_i-x'_i|\). Consequently, we have
\begin{equation}\label{eq:pair}
\norm{y-y'}=|z-z'|+\norm{x-x'}.
\end{equation}
This equality is the reason for using pairs. A slight reduction in the distance between two vectors can compensate for an increase in the distance between their corresponding yield levels.

Let \(\mathcal K\) be the set of all states defined in this manner, augmented by the origin. We first specify the dynamics on this set. Throughout the entire cube, we employ the well-known yield function
\[
r(y,a)=\big((y_1^++y_1^-)/2-5a_0\big)_+ .
\]
This function is 1-Lipschitz continuous; within the rectangular parallelepiped under consideration, it corresponds to the value \(z\), and at the origin, it is equal to zero. Both actions, when starting from the origin, lead to the state represented by \(x=0\) and \(z=0\). For this construction, we denote the two actions by a sign \(\sigma\in\{-1,1\}\). We define the update for the vector component as follows:
\[
f_\sigma(x)=(\rho x_2,\ldots,\rho x_p,\rho x_1+\sigma a_0/2).
\]
The shifted coordinates remain within the bounds of the rectangular parallelepiped. In the final coordinate, the original component has a magnitude of at most \(a_0\rho^p=a_0/2\), ensuring that the rectangular parallelepiped is preserved. The mapping reduces distances by a factor of \(\rho\). For a non-negative function \(g\) of \(x\), we update the remaining coordinate according to
\[
z\longmapsto\min\{2a_0,z+g(x)\}.
\]
Assume that the difference between two values of \(g\) is at most \((1-\rho)\) times the distance between their corresponding arguments. Then, the new reward levels differ by at most
\(|z-z'|+(1-\rho)\norm{x-x'}\). Adding the distance \(\rho\norm{x-x'}\) between the new vectors yields precisely the bound required in \eqref{eq:pair}. The same distance condition also applies to comparisons with the origin, since the cuboid under consideration has a diameter of at most \(1/2\) and its distance from the origin is at least \(1/2\).

\subsection{Choosing the action sequence that earns the increments}

Let \(m=\lfloor(\log_2 R_0)/2\rfloor\) and \(L=mp\). Consider the \(2^L\) sign sequences of length \(L\). We group together sequences that can be transformed into one another via cyclic shifts, as their infinite repetition generates the same set of phases in each case. Since each group contains at most \(L\) sequences, there are at least \(2^L/L\) such groups. We identify each group by a representative word \(w\).

Repeating \(w\) results in a unique periodic trajectory for the vector component, because one complete cycle reduces the distances by a factor of \(\rho^L < 1\). Let \(C_w\) be the finite set of points on this trajectory. We must determine the distance between the sets corresponding to different words. To do this, we extend the sign sequences periodically in both temporal directions, denoting the sign at an integer time \(t\) as \(\sigma_t\). At a given time \(t\), the coordinate \(p-j\) of the periodic trajectory (for \(0\le j<p\)) is given by:
\[
x_{p-j}(t)=a_0\rho^j
\sum_{i=0}^\infty \sigma_{t-1-j-ip}\,2^{-i-1}.
\]
In this expression, a sign contributes to the final coordinate with a weight of \(a_0/2\); it shifts by \(j\) positions (scaled by a factor of \(\rho^j\)) and is reduced by a factor of 2 with each complete traversal of the \(p\) coordinates.

The signs in this summation repeat every \(m\) terms. If each minus sign is replaced by a zero and each plus sign by a one, an integer \(u_j\) can be defined whose binary representation (starting with the most significant bit) is given by the first \(m\) of these bits. Summing the periodic binary fraction yields:
\[
x_{p-j}(t)=a_0\rho^j\left(\frac{2u_j}{2^m-1}-1\right).
\]
The \(p\) integers allow for the complete reconstruction of the original \(L\) signs. Consequently, any two points belonging to different groups must differ in at least one of these integers, regardless of the chosen phases. Since \(\rho^j\ge1/2\), the distance between such points is at least \(a_0 2^{-m}\).

We now focus the increments on the neighborhood of one of these periodic sets. Let \(\lambda=a_0 2^{-m}/4\), and let \(\dist(x,C_w)\) denote the minimum distance from a point \(x\) to a set \(C_w\) with respect to the maximum norm. In the reference model, we set \(g=0\). For each group, we choose the alternative
\[
g_w(x)=(1-\rho)\big(\lambda-\dist(x,C_w)\big)_+ .
\]
The distance function to a fixed set is 1-Lipschitz continuous. Thus, all alternatives satisfy the required bound on the variations of \(g\). Due to the separation established above, the regions where these functions are positive are disjoint.

\subsection{How a small increment produces a fixed value gap}

After the first step from the origin, the signs of \(w\) begin to repeat. Starting from \(x=0\), the distance to the corresponding periodic point after \(t\) additional steps is at most \(a_0\rho^t\). From \(t=(m+3)p\) onwards, this distance is at most \(\lambda/2\). Consequently, the amount offered in each subsequent step is at least
\[
\frac{(1-\rho)\lambda}{2}
\ \ge\ \frac{a_0\,2^{-m}}{16p}
\ \ge\ \frac{\sqrt{R_0}}{128H}
\ \ge\ \frac2H .
\]
Here, the inequality \(1-2^{-1/p}\ge1/(2p)\) follows from the concavity of \(1-2^{-v}\) on the interval \(0\le v\le1\), and the relation \(2^{-m}\ge R_0^{-1/2}\) follows from the choice of \(m\).

After at most \(\lceil H/8\rceil\) further steps, the reward reaches its maximum value of \(2a_0=1/4\) and remains there. Including the first step, this requires at most \(1+(m+3)p+\lceil H/8\rceil\le H\) steps, given that \(m+3\le R_0/4\) holds in the range under consideration. The normalized value at the origin is therefore at least \(\gamma^H/4\ge1/16\). The reference value is zero. For any tolerance under consideration, this distance is greater than \(2\eta\).

\subsection{Keeping arbitrary queries from revealing the answer}

It remains to define the transitions for the remainder of the cube. An arbitrary extension could potentially allow the hidden group to be uncovered through a cleverly chosen query. The following explicit extension limits this possibility.

For a group \(w\), a sign \(\sigma\), and an output coordinate \(j\), let \(F_{w,\sigma,j}\) denote the coordinate of the successor state on \(\mathcal K\). We use the index \(0\) for the reference model. For any \(y\) within the cube, we define:
\begin{equation}\label{eq:extension}
\widetilde F_{w,\sigma,j}(y)=
\min\left\{1,\ \min_{s\in \mathcal K}
\big[F_{w,\sigma,j}(s)+\norm{y-s}\big]\right\}.
\end{equation}
This is the scalar Lipschitz extension formula by \citet{mcshane}, applied independently to each coordinate and capped at one. Due to compactness, the minimum is guaranteed to exist. Each term within the minimum changes by at most the magnitude of the shift in \(y\); consequently, the same holds for the minimum itself. On \(\mathcal K\), choosing \(s=y\) recovers the original value, while the distance constraint precludes any smaller values. Thus, the extended mapping is non-expansive and preserves the trajectories already analyzed.

Consider a fixed query and a specific output coordinate. For the reference model, we select an \(s\) that achieves the inner minimum. In any represented state, the output for each alternative-viewed coordinate-wise-is at least as large as the output of the reference model, since the increments can only increase the value \(z\). For this specific $s$, at most one alternative can differ from the reference model. For any other alternative, substituting the same minimizer into \eqref{eq:extension} yields an upper bound equal to the value of the reference model. Furthermore, due to the coordinate-wise ordering, the value is also bounded from below by this same value. Consequently, a change in this coordinate can occur for at most one alternative.

There are only $2p$ coordinates that can change. Therefore, any arbitrary query?even one outside the set of represented states-can distinguish between at most $2p$ alternatives. Our counting argument \eqref{eq:count} provides an expected number of calls for the reference model that is at least $2^L/(6pL)$. Since $p \le L$, the logarithm of one plus this lower bound is at least a multiple of $L$. Moreover, in the range under consideration, $L \asymp d\log(H/d)$.

This proves the missing term in \eqref{eq:normalized}. The two examples need not be combined into a single process. Any method that works for an arbitrary process must cover both examples; furthermore, the maximum of two non-negative lower bounds is always at least half of their sum. Together with the algorithm from Section~\ref{sec:switch}, this yields the claimed normalized rate.

\clearpage
\phantomsection
\end{document}